\documentclass[11pt,a4paper,reqno]{amsart}
\usepackage[hmargin=30mm,vmargin=34mm,headheight=14pt,headsep=15pt]{geometry}
\usepackage[T1]{fontenc}
\usepackage{lmodern}
\usepackage{amssymb,mathtools}
\usepackage{microtype}
\usepackage{tikz}
\usepackage[hidelinks]{hyperref}
\ifdefined\pdfinfoomitdate\pdfinfoomitdate=1\relax\fi

\newtheorem{theorem}{Theorem}[section]
\newtheorem{proposition}[theorem]{Proposition}
\newtheorem{lemma}[theorem]{Lemma}
\newtheorem{corollary}[theorem]{Corollary}
\theoremstyle{definition}\newtheorem{definition}[theorem]{Definition}
\theoremstyle{remark}\newtheorem{remark}[theorem]{Remark}
\newcommand{\conv}{\operatorname{conv}}
\newcommand{\id}{\operatorname{id}}
\newcommand{\intr}{\operatorname{int}}
\newcommand{\im}{\operatorname{im}}

\title[Linear retracts of algebraic FS-lattices]
  {An FS-Lattice Need Not Be a Linear Retract\\
   of an Algebraic FS-Lattice}

\author[X. Xi]{Xiaoyong Xi}
\address[Xiaoyong Xi]{School of Mathematics and Statistics,\newline
  Jiangsu Normal University, Jiangsu, China}
\email{\href{mailto:xixy@yctu.edu.cn}{xixy@yctu.edu.cn}}

\author[C. Shen]{Chong Shen}
\address[Chong Shen]{School of Mathematical Sciences,\newline
  Beijing University of Posts and Telecommunications, Beijing, China.\newline
  Key Laboratory of Mathematics and Information Networks\newline
  (Beijing University of Posts and Telecommunications), Ministry of Education}
\email{\href{mailto:shenchong0520@163.com}{shenchong0520@163.com}}

\author[D. Zhao]{Dongsheng Zhao}
\address[Dongsheng Zhao]{Mathematics and Mathematics Education,\newline
  National Institute of Education, Nanyang Technological University,\newline
  1 Nanyang Walk, Singapore 637616}
\email{\href{mailto:dongsheng.zhao@nie.edu.sg}{dongsheng.zhao@nie.edu.sg}}

\date{}
\hypersetup{
  pdftitle={An FS-Lattice Need Not Be a Linear Retract of an Algebraic FS-Lattice},
  pdfauthor={Xiaoyong Xi, Chong Shen, Dongsheng Zhao},
  pdfkeywords={FS-lattice, linear retract, finite separation, linear deflation, convex body}
}

\begin{document}

\begin{abstract}
We answer a question of Huth, Jung and Keimel by showing that an
\mbox{FS-lattice} need not be a linear retract of an algebraic one.
\end{abstract}
\maketitle

\section{Introduction}
\label{sec:intro}

Let $L$ be a complete lattice. A map $f:L\to L$ is \emph{finitely
separated from the identity} if some finite set $M\subseteq L$ satisfies
\[
 \forall x\in L\ \exists m\in M:\qquad f(x)\le m\le x.
\]
Such a map is a \emph{subidentity}, meaning that $f(x)\le x$ for
all $x$. Every subidentity with finite image is finitely separated
by its image. We ask whether one can pass from finite
separation to finite image when approximating the identity by
\emph{linear} maps, that is, maps preserving arbitrary joins,
including the empty join.

Jung~\cite{Jung} introduced finite separation for Scott-continuous
maps, which preserve directed suprema. See also
\cite[Definition~4.2.9]{AJ}. Huth, Jung and Keimel adapted this
notion to complete lattices and linear maps \cite{HJK94,HJK}.
Following \cite[Section~4]{HJK}, we say that
$L$ is a \emph{linear FS-lattice} if $\id_L$ is the pointwise
supremum of a directed family of finitely separated linear maps.
A \emph{linear deflation} is a linear subidentity with finite image.
Throughout, FS-lattice means linear FS-lattice. For a related
theory in which joins need not all exist and maps preserve those
that do exist, see Yuan, Zhang and Kou~\cite{YZK}.

Huth, Jung and Keimel asked whether every FS-lattice is a linear
retract of an algebraic FS-lattice
\cite[Section~7.2, after Theorem~7.3]{HJK}. By their
Theorems~7.2 and~7.3, this is equivalent to asking whether the
identity on every FS-lattice is a directed supremum of linear
deflations. They proved the assertion for distributive FS-lattices
\cite[Theorem~7.4]{HJK}. We give a counterexample in general.

For $t>0$, let $B_t$ be the closed Euclidean disk centred at zero
with radius $t$. Fix $0<r<R$, and put
\[
 A=A_{r,R}=\{C\subseteq\mathbb R^2:C\text{ is compact and convex},
                                      \ B_r\subseteq C\subseteq B_R\}.
\]
The order is inclusion. Its bottom and top are $B_r$ and $B_R$.
Nonempty meets are intersections and nonempty joins are closed convex
hulls of unions. The empty meet is $B_R$ and the empty join is $B_r$.
Every member of $A$ has nonempty interior since it contains $B_r$.

\begin{theorem}\label{thm:main}
For every $0<r<R$, the lattice $A_{r,R}$ is a linear FS-lattice,
but it is not a linear retract of an algebraic FS-lattice.
In particular, $A_{1,2}$ is a counterexample to the Huth--Jung--Keimel
question.
\end{theorem}

We prove a more precise statement about finite-image maps. A
\emph{rank-one map} in this paper is a map of the form
\[
 \rho_{Z,K}(C)=
 \begin{cases}B_r,&C\subseteq Z,\\ K,&C\nsubseteq Z,\end{cases}
 \qquad Z,K\in A.
\]
This map is linear because a join is contained in $Z$ exactly when
all its terms are contained in $Z$. Conversely, any linear map
$A\to A$ with at most two values has this form. It sends $B_r$ to
$B_r$, and the inputs sent to $B_r$ are closed under taking smaller
inputs and arbitrary joins. Their join is thus the largest input
sent to $B_r$, which we call the \emph{kernel}. For a nonconstant
$\rho_{Z,K}$ the kernel is $Z$. If $K=B_r$ or $Z=B_R$, the map is
constant and its kernel is $B_R$.

We call the supremum of the rank-one subidentities the
\emph{rank-one envelope} $E$. In the terminology of
Schreiner~\cite[Sections~2--3]{Schreiner}, the maps $\rho_{Z,K}$
are basic tight maps, and a \emph{tight map} is an arbitrary join
of such maps. Thus $E$ is the greatest tight map below $\id_A$,
since each term of a join below $\id_A$ is itself below $\id_A$.
This is the map denoted by $F$ in \cite[Theorem~5]{Schreiner}.
For a modern treatment of tight maps see \cite{dLS}.

For the lattice $A$ we show that allowing \emph{all} linear
deflations gives exactly the same bound. More precisely,
\begin{equation}\label{eq:finite-envelope-main}
 \bigvee\{\delta:A\to A\mid \delta\text{ is a linear deflation}\}
       =E<\id_A.
\end{equation}
Here $E<\id_A$ means $E(C)\subseteq C$ for every $C\in A$, with
strict inclusion for at least one $C$.


The paper is organized as follows. Section~\ref{sec:order-preliminaries}
introduces the notation and shows that every linear retract of an
algebraic FS-lattice admits a finite-image linear approximate identity.
Section~\ref{sec:geometry} proves finite separation for radial
contractions and computes $E$ on a family of generators of $A$.
In Section~\ref{sec:finite-bound} we regularize the inputs of a linear
deflation and prove that it lies below $E$ by considering the largest
admissible scale. Section~\ref{sec:conclusion} completes the proof of
Theorem~\ref{thm:main} and determines exactly which radial contractions
lie below $E$.

\section{Preliminaries}
\label{sec:order-preliminaries}

We use standard notation from convex geometry
\cite[Chapter~1]{Schneider}. A \emph{convex body} here is a compact
convex subset of $\mathbb R^2$ with nonempty interior.
We write $|x|=\lVert x\rVert$ for the Euclidean norm and $x\cdot y$
for the scalar product. For sets $C,D\subseteq\mathbb R^2$ and
$t\in\mathbb R$, we put $tC=\{tx:x\in C\}$ and
$C+D=\{x+y:x\in C,\ y\in D\}$, the Minkowski sum. We use $\conv$
for the convex hull, an overline for Euclidean closure, $\intr$ for
interior, and $\partial$ for boundary. For points $x,y$ in the plane,
$[x,y]$ denotes the closed line segment joining them.

A point of a convex set is \emph{extreme} if it lies on no open
segment joining two distinct points of the set. A convex body is
\emph{strictly convex} if every such open segment lies in its
interior. Compactness of convex bodies refers to the Euclidean topology.

We will use the fact that the convex hull of a finite union of
nonempty compact convex sets $K_1,\ldots,K_m$ is compact. Indeed,
grouping the terms of each convex combination by the set $K_i$
from which they come gives
\begin{equation}\label{eq:finite-hull}
 \conv\Bigl(\bigcup_{i=1}^m K_i\Bigr)=
 \Bigl\{\sum_{i=1}^m a_i y_i : y_i\in K_i,\quad a_i\ge0,\quad
                              \sum_{i=1}^m a_i=1\Bigr\}.
\end{equation}
The set on the right is the continuous image of a compact parameter
set. In particular, nonempty finite joins in $A$ require no closure
after taking the convex hull.

A \emph{complete lattice} $L$ is a partially ordered set in which
every subset $S$ has a least upper bound $\bigvee S$ (its join) and
a greatest lower bound $\bigwedge S$ (its meet). Its bottom or zero
is $\bot_L=\bigvee\varnothing$, and its top is
$\top_L=\bigwedge\varnothing$. We write $[a,b]=\{x:a\le x\le b\}$
for an order interval. A~lattice is \emph{distributive} if
$a\wedge(b\vee c)=(a\wedge b)\vee(a\wedge c)$ for all $a,b,c$.

A subset $S$ of a partially ordered set is \emph{directed} if it is
nonempty and every two members have an upper bound in $S$.
A map is \emph{monotone} if it preserves the order, and
\emph{Scott-continuous} if it is monotone and preserves all existing
directed suprema. An element
$k$ of a complete lattice $D$ is \emph{compact} if, whenever
$k\leq\bigvee S$ for a directed set $S$, one has $k\leq s$ for some
$s\in S$. The lattice is \emph{algebraic} if every element is a
directed supremum of compact elements below it.

\begin{definition}\label{def:linear}
A map $f:L\to M$ between complete lattices is \emph{linear} if
\[
 f\left(\bigvee S\right)=\bigvee_{x\in S} f(x)
 \qquad\text{for every }S\subseteq L.
\]
In particular, $S=\varnothing$ gives $f(\bot_L)=\bot_M$.
\end{definition}

We write $\im f=\{f(x):x\in L\}$ for the image of $f$.
Linearity of maps between lattices always has the meaning of
Definition~\ref{def:linear}. Linear functionals on Euclidean space
have their usual vector-space meaning.
Every linear map is monotone, since $x\le y$ implies
$f(x)\vee f(y)=f(x\vee y)=f(y)$. We order maps pointwise, so
$f\le g$ means $f(x)\le g(x)$ for all $x$. The pointwise join
of linear maps is linear because arbitrary joins commute with one
another.

Write $\id_L$ for the identity on $L$ and $gf$ for $g\circ f$.
An \emph{approximate identity} on $L$ is a directed family of
self-maps with pointwise supremum $\id_L$. In a finite-image
approximate identity each map has finite image, with no common
finite range required. For iterates we put $f^0=\id_L$ and
$f^{n+1}=ff^n$. A map is \emph{idempotent} if $f^2=f$.
Following \cite[Section~7.1]{HJK}, we do not require linear
deflations to be idempotent.

We say that $L$ is a \emph{linear retract} of $D$ if there are
linear maps $e:L\to D$ and $\pi:D\to L$ with $\pi e=\id_L$.
The pair $(e,\pi)$ is a linear retraction onto $L$.

To obtain the necessary condition for a linear retract, we recall
the argument of \cite[Lemma~7.1 and Proposition~7.1]{HJK}.
A suitable iterate of a finitely separated map has finite image
and retains every fixed point of the original map.

\begin{lemma}\label{lem:finite-iterate}
Let $D$ be a complete lattice and $f:D\to D$ a monotone map finitely
separated from the identity
by a finite set $M$ of cardinality $m$. Then $f^{2m}$ is idempotent
and has image contained in $M$. If $f$ is linear, so is $f^{2m}$.
\end{lemma}
\begin{proof}
Finite separation implies $f\leq\operatorname{id}_D$. We claim that
$f^{2m}=f^{2m+1}$. Otherwise, for some $x$, the orbit $x_i=f^i(x)$
has $2m+1$ strict successive decreases. An equality at an earlier
step would make all later steps equal. Choose $a_i\in M$ with
\[
 x_{i+1}\leq a_i\leq x_i\qquad(0\leq i\leq2m).
\]
If $j\geq i+2$, then
$a_i\geq x_{i+1}>x_j\geq a_j$, so $a_i\ne a_j$.
Each member of $M$ can therefore occur at most twice among the
$2m+1$ choices, a contradiction.

Put $d=f^{2m}$. The established identity implies $fd=d$ and $d^2=d$.
Every value $y$ of $d$ is fixed by $f$, and finite separation gives
$y=f(y)\leq a\leq y$ for some $a\in M$. Thus $y=a\in M$.
Composition preserves linearity, proving the last assertion.
\end{proof}

\begin{lemma}\label{lem:algebraic-finite-approximation}
If $D$ is an algebraic linear FS-lattice, then its identity is the
directed supremum of idempotent finite-image linear subidentities.
\end{lemma}
\begin{proof}
Write $\operatorname{id}_D=\bigvee_i f_i$ for a directed family of
finitely separated linear maps. For each compact $k$, compactness
applied to $k=\bigvee_i f_i(k)$ gives an index $i$ with $f_i(k)=k$.
Lemma~\ref{lem:finite-iterate} supplies an idempotent finite-image
linear subidentity that still fixes $k$.

The family $\mathcal D$ of all idempotent linear deflations on $D$ is
directed. It contains the constant-bottom map. If $d,e\in\mathcal D$,
their pointwise join $h=d\vee e$ is linear and has finite image,
because its values are joins of one value of $d$ and one of $e$.
Moreover $h\leq\operatorname{id}_D$, and
\[
 h^2\leq h,
 \qquad h^2\geq d^2\vee e^2=d\vee e=h.
\]
Thus $h\in\mathcal D$. Finally, if $k\leq x$ is compact, a member
$d$ fixing $k$ satisfies $k=d(k)\leq d(x)$. Algebraicity now gives
$x\leq\bigvee_{d\in\mathcal D}d(x)\leq x$ for every $x\in D$.
\end{proof}

\begin{proposition}\label{prop:retract-necessary}
If $A$ is a linear retract of an algebraic linear FS-lattice, then
$\operatorname{id}_A$ is a directed supremum of finite-image linear
subidentities.
\end{proposition}
\begin{proof}
Let $e:A\to D$ and $\pi:D\to A$ be linear with $\pi e=\operatorname{id}_A$.
Take the family $(d_i)$ from Lemma~\ref{lem:algebraic-finite-approximation}. The maps $\pi d_i e$
are linear, have finite image, and lie below $\pi e=\operatorname{id}_A$.
They form a directed family, and preservation of joins by $\pi$ gives
\[
 \bigvee_i \pi d_i e
 =\pi\left(\bigvee_i d_i\right)e
 =\pi e=\operatorname{id}_A. \qedhere
\]
\end{proof}

It therefore suffices to bound all linear deflations on $A$ by a
single map strictly below the identity. Right adjoints will allow
us to express inequalities between outputs as conditions on inputs.
For maps $f:L\to M$ and $g:M\to L$, we call $g$ a \emph{right
adjoint} of $f$ if $f(a)\le b$ is equivalent to $a\le g(b)$ for
all $a\in L$ and $b\in M$. Thus $g(b)$ is the largest input whose
output is at most $b$.

We use the following facts about Galois connections
\cite[Section~O-3]{CLD}.

\begin{lemma}\label{lem:adjoints}
For a linear map $f:L\to M$ between complete lattices, define
\[
 f_*(b)=\bigvee\{a\in L:f(a)\leq b\}.
\]
Then
\[
 f(a)\leq b\quad\Longleftrightarrow\quad a\leq f_*(b),
\]
and $f_*$ preserves all meets. Conversely, every map with a right
adjoint preserves all joins. If $g:M\to N$ is also linear between
complete lattices, then $(gf)_*=f_*g_*$.
\end{lemma}
%

\section{Finite separation and the rank-one envelope}
\label{sec:geometry}

We first show that finitely separated linear maps approximate
$\id_A$. We then compute $E$ on elementary bodies and show that
rank-one subidentities alone cannot approximate $\id_A$.

\subsection{Radial contractions}
\label{sec:fs}
For $0<\lambda<1$, define
\begin{equation}\label{eq:contraction}
 F_\lambda(C)=\conv(B_r\cup\lambda C).
\end{equation}
The inner disk is reinserted after shrinking so that the output stays
in $A$. The key geometric fact is that $\lambda C$ lies inside $C$
with a margin of at least $(1-\lambda)r$. This lets one choose a
\emph{single finite grid} that works for every input body.

\begin{theorem}\label{thm:convex-fs}
The lattice $A$ is a linear FS-lattice. The maps $F_\lambda$ in
\eqref{eq:contraction}, ordered by increasing $\lambda$, form a
finitely separated linear approximate identity.
\end{theorem}
\begin{proof}
Since $0\in C$ and $C$ is convex, $\lambda C\subseteq C$, and therefore
$F_\lambda(C)\subseteq C$. For a nonempty family $(C_i)$, scaling
commutes with closed convex hulls, so
\[
 F_\lambda\Bigl(\bigvee_i C_i\Bigr)
 =\overline{\conv}\Bigl(B_r\cup\bigcup_i\lambda C_i\Bigr)
 =\bigvee_i F_\lambda(C_i).
\]
Also $F_\lambda(B_r)=B_r$, so $F_\lambda$ preserves the empty join.

Choose $\eta>0$ with $\eta<(1-\lambda)r$. Take a sufficiently fine square
grid and let $P$ be the finite set of vertices of all grid cells meeting
$B_{\lambda R}$, with mesh chosen so that every such cell has diameter at most
$\eta$. Thus every point of $B_{\lambda R}$ lies in the convex hull of vertices
of $P$ at distance at most $\eta$ from it. Moreover
\[
 P\subseteq B_{\lambda R+\eta}\subseteq B_R.
\]
For $x\in C$, convexity gives
\begin{equation}\label{eq:margin}
 \lambda x+(1-\lambda)B_r\subseteq C.
\end{equation}
Every vertex of a grid cell containing $\lambda x$ is therefore an interior
point of $C$, because its distance from $\lambda x$ is at most
$\eta<(1-\lambda)r$. In particular,
\[
 \lambda C\subseteq\conv(P\cap C).
\]
Consequently the member
\[
 M_C=\conv\bigl(B_r\cup(P\cap C)\bigr)
\]
of the finite family
$\{\conv(B_r\cup Q):Q\subseteq P\}$ satisfies
$F_\lambda(C)\subseteq M_C\subseteq C$. This proves finite separation.

If $\lambda\leq\mu$, then $\lambda C\subseteq\mu C$, since $0\in C$.
The family is therefore directed. Every $x\in C$ is the limit of $\lambda x$
as $\lambda\uparrow1$. Taking the closed convex hull of the union gives
$\bigvee_{0<\lambda<1}F_\lambda(C)=C$.
\end{proof}

\subsection{The rank-one envelope on elementary bodies}
\label{sec:rankone-geometry}

For $x\in B_R$, the \emph{elementary body}
$P_x=\conv(B_r\cup\{x\})$ is the least member of $A$ containing $x$.
These bodies generate $A$ under joins, since
$C=\bigvee_{x\in C}P_x$ for every $C\in A$. Consequently we can
compare linear maps by comparing their values on all $P_x$.

These generators also show why the distributive case of
\cite[Theorem~7.4]{HJK} does not apply. Take $r<s<R$,
$x=(s,0)$ and $z_\pm=(s,\pm\sqrt{R^2-s^2})$. As the midpoint of
$z_+$ and $z_-$, $x$ belongs to $P_{z_+}\vee P_{z_-}$.
In each of $P_x,P_{z_+},P_{z_-}$
the first coordinate attains $s$ only at the defining point.
Thus both $P_x\cap P_{z_\pm}$ have maximum first coordinate strictly
less than $s$, as does their join. Hence
\[
 (P_x\cap P_{z_+})\vee(P_x\cap P_{z_-})
 \subsetneq P_x\cap(P_{z_+}\vee P_{z_-}).
\]

Fix $p\in B_R\setminus B_r$. If a rank-one subidentity has a
nonzero value containing $p$, it must send $P_z$ to $B_r$ whenever
$p\notin P_z$. Accordingly, put
\[
 T_p=\{z\in B_R:p\in P_z\},\qquad
 Z_p=\overline{\conv}(B_R\setminus T_p),\qquad
 \rho_p=\rho_{Z_p,P_p}.
\]
Since $B_r\subseteq B_R\setminus T_p$, we have $Z_p\in A$.
If $p\notin C$, then $p\notin P_z$ for every $z\in C$, whence
$C\subseteq Z_p$. Thus $\rho_p$ lies below the identity.
Conversely, let $\rho_{Z,K}$ be a nonconstant rank-one subidentity.
For each $p\in K\setminus B_r$ the observation above gives
$B_R\setminus T_p\subseteq Z$ and therefore $Z_p\subseteq Z$.
Whenever $\rho_{Z,K}(C)=K$, all these $\rho_p$ take the value $P_p$
at $C$. Since their join at $C$ contains $K$, we obtain
\begin{equation}\label{eq:elementary-rank-one}
 E=\bigvee_{p\in B_R\setminus B_r}\rho_p.
\end{equation}

We first compute the kernel $Z_p$. For $r\le |p|\le R$, define
\[
 c_p=r^2+\sqrt{R^2-r^2}\sqrt{|p|^2-r^2}.
\]
We include the value $c_p=r^2$ at $|p|=r$ for use in a limit.
For $r<|p|\le R$ we claim that
\begin{equation}\label{eq:point-rankone-kernel}
 Z_p=B_R\cap\{z:p\cdot z\le c_p\}.
\end{equation}
For $|p|=R$, the point $p$ is extreme in $B_R$, so $T_p=\{p\}$
and $Z_p=B_R$, as claimed.

Suppose $r<t=|p|<R$ and rotate coordinates so that $p=(t,0)$.
For $z=(a,b)\ne p$, membership of $p$ in $P_z$ is equivalent to
the ray $p-\gamma(z-p)$, $\gamma\ge0$, meeting $B_r$. Minimizing
$(t-\gamma(a-t))^2+\gamma^2b^2$ over $\gamma\ge0$ shows that
this requires $a>t$ and is then equivalent to
$(t^2-r^2)b^2\le r^2(a-t)^2$. Including $z=p$, we obtain
\[
 T_p=\left\{(a,b)\in B_R:a\ge t,\quad
                   |b|\le\frac{r(a-t)}{\sqrt{t^2-r^2}}\right\}.
\]
On $[t,R]$ the decreasing function $\sqrt{R^2-a^2}$ and the
increasing function $r(a-t)/\sqrt{t^2-r^2}$ cross exactly once.
Squaring and solving for $a>t$ gives $a=d=c_p/t$. Thus $T_p$ contains the
entire cap $a\ge d$ of $B_R$, whereas the outer arc $a<d$ lies
outside $T_p$. The closed convex hull of that arc is the opposite
cap $a\le d$, since each of its vertical chords has endpoints on
the closure of the arc. This proves \eqref{eq:point-rankone-kernel}.

Since $P_x\subseteq Z_p$ exactly when $x\in Z_p$, we have
\[
 \rho_p(P_x)=P_p\quad\Longleftrightarrow\quad p\cdot x>c_p
 \qquad (p\in B_R\setminus B_r).
\]
Write $W_x=E(P_x)$. Outside $B_r$ the corresponding weak inequality
characterizes membership in $W_x$, while the strict inequality
characterizes membership in its interior.

\begin{lemma}\label{lem:pointwise-rankone-convex}
Let $x\in B_R$. For every $p\in B_R\setminus B_r$,
\begin{equation}\label{eq:boundary-test}
 p\in W_x\iff p\cdot x\ge c_p,\qquad
 p\in\intr W_x\iff p\cdot x>c_p.
\end{equation}
If $|x|<R$, then $W_x$ is strictly convex. If $|x|=R$, then
$W_x=P_x$. For a unit vector $e$ and $r\le s\le R$,
\begin{equation}\label{eq:tau}
 \max\{u:ue\in W_{se}\}
 =\tau(s):=\frac{rR^2}{rs+\sqrt{R^2-r^2}\sqrt{R^2-s^2}}.
\end{equation}
\end{lemma}
\begin{proof}
By \eqref{eq:elementary-rank-one} and \eqref{eq:point-rankone-kernel},
$W_x$ is the closed convex hull of
\[
 S_x=B_r\cup\{p\in B_R\setminus B_r:p\cdot x>c_p\}.
\]
We compute $\overline{S_x}$ and show that it is already convex.
If $s=|x|\le r$, then $W_x=B_r$ and $p\cdot x\le r|p|<|p|^2\le c_p$
for $r<|p|\le R$. This proves the assertions in this case, including
$\tau(r)=r$.

Suppose $r<s\le R$. Take coordinates $x=(s,0)$, $p=(u,v)$, and put
$A_0=R^2-r^2$ and $u_0=r^2/s$. Outside $B_r$ the inequality defining
$S_x$ becomes
\[
 su-r^2>\sqrt{A_0}\sqrt{u^2+v^2-r^2}.
\]
It is equivalent to $u>u_0$ and $v^2<g(u)$, where
\[
 g(u)=r^2-u^2+\frac{(su-r^2)^2}{A_0}.
\]
The non-strict test $p\cdot x\ge c_p$ is likewise equivalent outside
$B_r$ to $u>u_0$ and $v^2\le g(u)$.
To locate the end of the added region, put
$b_s=\sqrt{A_0(R^2-s^2)}$. Factoring gives
\[
 A_0 R^2 g(u)=
 \bigl(rR^2-(rs+b_s)u\bigr)\bigl(rR^2-(rs-b_s)u\bigr).
\]
For $s<R$ the second factor $r(R^2-su)+b_su$ is positive on
$[u_0,R]$, and $g(r)>0>g(s)$. Thus $g$ first vanishes there at
$u=\tau(s)\in(r,s)$. When $s=R$, both factors vanish at $R$ and
$g(u)=r^2(R-u)^2/A_0$. On $[u_0,\tau(s)]$ the outer disk imposes
no further restriction since $0\le su-r^2\le A_0$ implies
$g(u)\le R^2-u^2$.

Consequently the vertical sections of $\overline{S_x}$ are
$[-h(u),h(u)]$, where
\[
 h(u)=
 \begin{cases}
  \sqrt{r^2-u^2},&-r\le u\le u_0,\\
  \sqrt{g(u)},&u_0\le u\le\tau(s).
 \end{cases}
\]
Indeed, $g(u)\ge r^2-u^2$, with equality at $u_0$. For
$u_0<u<\tau(s)$, both endpoints $(u,\pm\sqrt{g(u)})$ are limits
of points on the same vertical line with $v^2<g(u)$. The point
$(\tau(s),0)$ is approached along the horizontal axis. The two
pieces of $h$ agree in value and first derivative at $u_0$.
On $u_0<u<\tau(s)$,
\[
 (\sqrt g)''(u)=\frac{r^2(s^2-R^2)}{A_0 g(u)^{3/2}}\le0.
\]
Thus $h$ is concave and $\overline{S_x}$ is convex, so
$W_x=\overline{S_x}$. The sections give both tests in
\eqref{eq:boundary-test} and the endpoint in \eqref{eq:tau}.
For $s<R$ the two pieces together are strictly concave. For points
of $W_x$ with distinct first coordinates, strict concavity places
the open segment between them strictly between the two graphs.
The same holds for a vertical segment with distinct endpoints,
since the sections at $-r$ and $\tau(s)$ are singletons. Thus
$W_x$ is strictly convex. For $s=R$ the added pieces
are the two tangent segments from $x$ to $B_r$, giving $W_x=P_x$.
\end{proof}

\begin{corollary}\label{cor:strict-gap}
For every $x\in B_R$ with $r<|x|<R$, one has $x\notin E(P_x)$.
In particular $E<\id_A$.
\end{corollary}
\begin{proof}
For $r<|x|<R$ we have $c_x>|x|^2$. By
\eqref{eq:boundary-test}, $x\notin W_x$, whereas $x\in P_x$.
\end{proof}

\begin{figure}[htbp]
\centering
\begin{tikzpicture}[scale=1.35,>=stealth]
 \fill[gray!18] ({sqrt(3)},0) -- ({1/sqrt(3)},{sqrt(2/3)})
   arc[start angle=54.735610317,end angle=305.264389683,radius=1] -- cycle;
 \fill[blue!16] ({1/sqrt(3)},{sqrt(2/3)})
   arc[start angle=54.735610317,end angle=305.264389683,radius=1]
   -- plot[domain=-0.816496581:0.816496581,samples=80,variable=\t]
      ({(4-3*\t*\t)/(2*sqrt(3))},\t) -- cycle;
 \draw[gray,dashed] (0,0) circle[radius=2];
 \draw[gray!70] ({sqrt(3)},0) -- ({1/sqrt(3)},{sqrt(2/3)})
   arc[start angle=54.735610317,end angle=305.264389683,radius=1] -- cycle;
 \draw[blue!65!black,thick]
   plot[domain=-0.816496581:0.816496581,samples=80,variable=\t]
      ({(4-3*\t*\t)/(2*sqrt(3))},\t);
 \draw[black!65] (0,0) circle[radius=1];
 \draw[->,gray!70] (-1.35,0)--(2.35,0);
 \fill (0,0) circle[radius=0.025] node[below left] {$0$};
 \fill[blue!65!black] ({2/sqrt(3)},0) circle[radius=0.035];
 \fill[red!70!black] ({sqrt(3)},0) circle[radius=0.035];
 \draw[blue!65!black,<-] ({2/sqrt(3)},-0.04)--(1.52,-0.84)
   node[below right,fill=white,inner sep=1pt] {$2/\sqrt3$};
 \node[above right,red!70!black] at ({sqrt(3)},0) {$x=\sqrt3\,e_1$};
 \node at (-0.48,0.45) {$B_1$};
 \node[gray!80!black] at (-1.45,1.55) {$B_2$};
 \draw[blue!65!black,<-] (1.04,{sqrt((4-2*sqrt(3)*1.04)/3)})--(1.5,1.05)
    node[above] {$E(P_x)$};
 \draw[gray!80!black,<-] (1.43,0.21)--(2.12,0.7)
    node[right] {$P_x$};
\end{tikzpicture}
\caption{The explicit obstruction for $r=1$, $R=2$.
The blue region is $E(P_x)$. The grey extension completes $P_x$.
The envelope ends at $2/\sqrt3$ on the horizontal axis, before
the point $x=\sqrt3\,e_1$. In coordinates $(t,y)$, the added
blue boundary is the parabola
$t=(4-3y^2)/(2\sqrt3)$, for $|y|\le\sqrt{2/3}$.
The dashed circle is the fixed outer boundary $\partial B_2$.}
\label{fig:gap}
\end{figure}
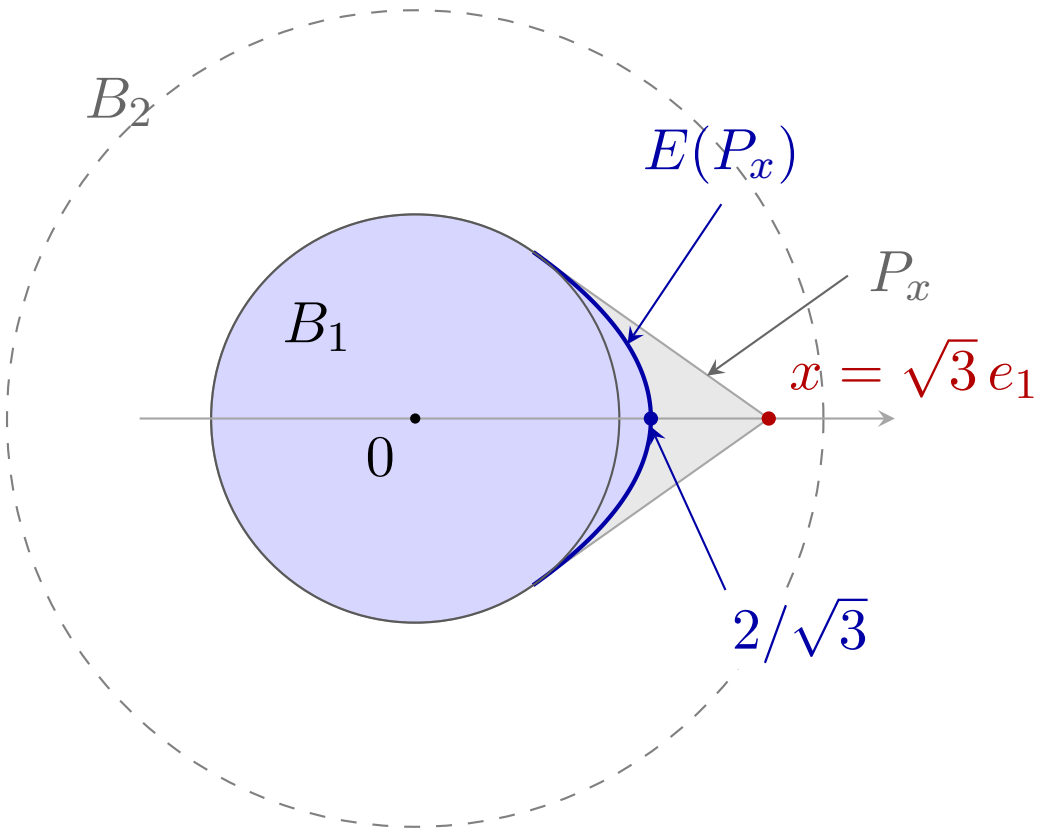

For example, write $e_1=(1,0)$. If $r=1$, $R=2$ and
$x=\sqrt3\,e_1$, the largest
first coordinate in $E(P_x)$ is $2/\sqrt3$, whereas $P_x$ contains
$x$ with first coordinate $\sqrt3$. The obstruction is therefore
visible at a single input, as shown in Figure~\ref{fig:gap}.

\newpage
\section{An upper bound for linear deflations}
\label{sec:finite-bound}

We prove that every linear deflation $\delta$ on $A$ lies below $E$.
Since the bodies $P_x$ generate $A$, it suffices to prove
$\delta(P_x)\subseteq W_x$ for all $x\in B_R$. We shall compare
$\delta(P_{\lambda x})$ with $W_x$ as $\lambda$ increases from zero
to one. The key observation is that near a possible point of contact,
finiteness of the image allows us to work with a single output bound.

\subsection{Strictly convex thresholds}
\label{sec:regularization}

For a linear map $f:A\to A$ and $D\in A$, we call the largest input
whose output is contained in $D$ the \emph{threshold} of $f$ at $D$.
It is the body $f_*(D)$ of Lemma~\ref{lem:adjoints}. In particular,
\begin{equation}\label{eq:threshold}
 f(P_y)\subseteq D\quad\Longleftrightarrow\quad y\in f_*(D)
 \qquad(y\in B_R),
\end{equation}
since $P_y$ is the least member of $A$ containing $y$.
We first arrange for these thresholds to be strictly convex.
The construction moves points on each radius while fixing the outer
circle.

\begin{lemma}\label{lem:regularization}
For $\varepsilon>0$ and $y\in B_R$, put
\[
 d_\varepsilon(y)=1+\varepsilon(R-|y|),\qquad
 h_\varepsilon(y)=\frac{y}{d_\varepsilon(y)},\qquad
 H_\varepsilon(C)=\overline{\conv}\bigl(B_r\cup h_\varepsilon(C)\bigr).
\]
The maps $H_\varepsilon:A\to A$ are linear subidentities and increase
pointwise to $\id_A$ as $\varepsilon\downarrow0$. For every $D\in A$,
the threshold
\[
 (H_\varepsilon)_*(D)=\{y\in B_R:h_\varepsilon(y)\in D\}
\]
is strictly convex.
\end{lemma}
\begin{proof}
Fix $\varepsilon$ and abbreviate $h=h_\varepsilon$ and
$d=d_\varepsilon$. Write $N$ for the displayed inverse image of $D$.
It is closed in $B_R$ by continuity of $h$, and contains $B_r$ since
$h(y)\in[0,y]$. Let $x,y$ be distinct points of $N$ and let
$z=(1-a)x+ay$, where $0<a<1$. We have $|z|<R$ and
\[
 h(z)=\alpha h(x)+\beta h(y),\qquad
 \alpha=\frac{(1-a)d(x)}{d(z)},\qquad
 \beta=\frac{a d(y)}{d(z)}.
\]
The triangle inequality gives $\alpha+\beta\le1$, with equality
only if $x$ and $y$ lie on the same closed ray from the origin.
If $\alpha+\beta<1$, convexity and $B_r\subseteq D$ imply
\[
 h(z)+(1-\alpha-\beta)B_r\subseteq D.
\]
If $x$ and $y$ lie on the same ray, the radial function
$s\mapsto s/(1+\varepsilon(R-s))$ is strictly increasing on $[0,R]$.
Hence $h(z)$ is a multiple by a factor in $(0,1)$ of the farther
of $h(x)$ and $h(y)$. This also places $h(z)$ in $\intr D$ by
\eqref{eq:margin}, including the case where one endpoint is zero.
In either case $z\in\intr N$, since $|z|<R$ and $h$ is continuous.
Thus $N\in A$ and $N$ is strictly convex.

As $D$ is closed and convex and contains $B_r$, we have
$H_\varepsilon(C)\subseteq D$ if and only if $C\subseteq N$.
Lemma~\ref{lem:adjoints} now proves linearity and the formula for
the right adjoint. The inclusion $h_\varepsilon(C)\subseteq C$
gives $H_\varepsilon(C)\subseteq C$. As $\varepsilon$ decreases,
$h_\varepsilon(y)$ moves outwards along $[0,y]$ towards $y$.
Since each $H_\varepsilon(C)$ is convex and contains zero, these
bodies increase and their join is $C$.
\end{proof}

For a linear deflation $\delta$, each $\delta H_\varepsilon$ is
again a linear deflation, with image contained in $\im\delta$.
By Lemmas~\ref{lem:adjoints} and~\ref{lem:regularization},
\begin{equation}\label{eq:regularization}
 (\delta H_\varepsilon)_*(D)=(H_\varepsilon)_*(\delta_*(D)),
 \qquad
 \bigvee_{\varepsilon>0}\delta H_\varepsilon=\delta.
\end{equation}
The first identity gives strictly convex thresholds for every
$\delta H_\varepsilon$. The second follows from preservation of
joins by $\delta$. Thus it suffices to prove the bound for maps
with strictly convex thresholds.

\subsection{Excluding a first contact}
\label{sec:contact}

Call $\lambda\in[0,1]$ \emph{admissible} for $\delta$ if
\begin{equation}\label{eq:admissible}
 \delta(P_{\lambda x})\subseteq W_x\qquad\text{for all }x\in B_R.
\end{equation}
At an admissible scale, an extreme point of $W_v$ outside the inner
disk can be excluded from all nearby outputs. Two different uses
of strict convexity enter the proof below.

\begin{lemma}\label{lem:exclude}
Let $\delta$ be a linear deflation with strictly convex thresholds,
and let $\lambda>0$ be admissible for $\delta$. If $|v|<R$ and
$p\in\partial W_v\setminus B_r$, there exist a neighbourhood $V$
of $\lambda v$ in $B_R$ and a body $D\in A$ such that
\[
 p\notin D,\qquad \delta(P_y)\subseteq D\quad(y\in V).
\]
\end{lemma}
\begin{proof}
We first show that $\delta(P_{\lambda z})\subseteq W_v$ for all $z$
in some open disk $U$ about $v$ contained in $B_R$. For each
$K\in\im\delta$ with $K\nsubseteq W_v$, choose $q_K\in K\setminus W_v$.
Then $|q_K|>r$, and \eqref{eq:boundary-test} gives $q_K\cdot v<c_{q_K}$.
There are only finitely many such $K$, so we can choose $U$ such
that all these inequalities remain strict with $v$ replaced by any
$z\in U$. Thus $K\nsubseteq W_z$ for each of these $K$. By
\eqref{eq:admissible} none can be the value $\delta(P_{\lambda z})$,
which proves the claim.

Now let
\begin{equation}\label{eq:avoid}
 D=\bigvee\{K\in\im\delta:K\subseteq W_v,\ p\notin K\}.
\end{equation}
The family is finite and contains $\delta(B_r)=B_r$. By
\eqref{eq:finite-hull} its join is the ordinary convex hull of its
union. Since $W_v$ is strictly convex by
Lemma~\ref{lem:pointwise-rankone-convex}, $p$ is extreme in $W_v$.
No convex combination of points in $W_v\setminus\{p\}$ can equal $p$.
Hence $p\notin D$. Finiteness matters here because taking a closure
could restore $p$. For example, each $P_{tp}$ with $0<t<1$ lies
in $W_v$ and omits $p$, yet $\bigvee_{0<t<1}P_{tp}=P_p$.

For $z\in U$ with $p\cdot z<c_p$, we have $p\notin W_z$.
The body $\delta(P_{\lambda z})$ is contained in $W_z$ by admissibility
and in $W_v$ by the first paragraph. It therefore occurs in
\eqref{eq:avoid}. By \eqref{eq:threshold} we conclude that
\[
 z\in U,\quad p\cdot z<c_p
 \quad\Longrightarrow\quad \lambda z\in\delta_*(D).
\]
The threshold is closed, so the implication also holds for
$z\in U$ with $p\cdot z=c_p$, by approaching $z$ from the strict
side. Since $p\cdot v=c_p$, take a unit vector $w$ perpendicular
to $p$ and choose $b>0$ with $v\pm bw\in U$. The two points
$\lambda(v\pm bw)$ in $\delta_*(D)$ are distinct because $\lambda>0$.
Strict convexity of this threshold puts their midpoint $\lambda v$
in its interior. Taking $V=\intr\delta_*(D)$ proves the assertion
by \eqref{eq:threshold}.
\end{proof}

We now show that if the largest admissible scale were less than one,
there would be a limiting pair $(v,p)$ to which
Lemma~\ref{lem:exclude} applies.

\begin{theorem}\label{thm:finite-bound}
Every linear deflation $\delta$ on $A$ satisfies $\delta\le E$.
\end{theorem}
\begin{proof}
By \eqref{eq:regularization} we may assume that all thresholds of
$\delta$ are strictly convex. The admissible scales include $[0,r/R]$,
since $P_{s x}=B_r$ whenever $0\le s\le r/R$ and $x\in B_R$.
For fixed $x$, the condition $\delta(P_{s x})\subseteq W_x$ is
equivalent to $s x\in\delta_*(W_x)$ and hence is closed in $s$.
Intersecting over all $x$ shows that there is a largest admissible
scale $\lambda\ge r/R>0$.

Suppose $\lambda<1$. Choose $\lambda_n\in(\lambda,1]$ decreasing
to $\lambda$. Since each $\lambda_n$ fails \eqref{eq:admissible},
there are $x_n\in B_R$ and
\begin{equation}\label{eq:failure}
 p_n\in\delta(P_{\lambda_n x_n})\setminus W_{x_n}.
\end{equation}
By compactness we may pass to a subsequence with $x_n\to v$ and
$p_n\to p$. We first exclude the two boundary cases.

Since $B_r\subseteq W_{x_n}$, we have $|p_n|>r$. Also,
$p_n\in P_{\lambda_n x_n}$ because $\delta\le\id_A$. Maximizing
$y\mapsto p_n\cdot y$ over this convex hull gives
\[
 |p_n|^2\le\max\{r|p_n|,\lambda_n p_n\cdot x_n\}
          =\lambda_n p_n\cdot x_n.
\]
The last equality follows from $r|p_n|<|p_n|^2$.
On the other hand, \eqref{eq:failure} and \eqref{eq:boundary-test}
give $p_n\cdot x_n<c_{p_n}$. Passing to the limit yields
\begin{equation}\label{eq:limit}
 |p|^2\le\lambda p\cdot v,\qquad p\cdot v\le c_p.
\end{equation}
If $|p|=r$, the continuous extension $c_p=r^2$ gives
$r^2\le\lambda r^2$, a contradiction. Hence $|p|>r$.

Write $p_n=(1-a_n)b_n+a_n\lambda_n x_n$, where $a_n\in[0,1]$
and $b_n\in B_r$. Passing to a further subsequence gives
$p=(1-a)b+a\lambda v$ with $a>0$, since $p\notin B_r$.
If $|v|=R$, then $\lambda v+(1-\lambda)B_r\subseteq P_v$ by
\eqref{eq:margin}. Consequently
$p+a(1-\lambda)B_r\subseteq P_v$, so $p\in\intr P_v=\intr W_v$.
This contradicts \eqref{eq:limit} and \eqref{eq:boundary-test}.
It follows that $|v|<R$.

We now change the input parameter so that we can apply admissibility
at the fixed scale $\lambda$ without taking a limit through $\delta$.
Put $z_n=(\lambda_n/\lambda)x_n$. Since $z_n\to v$,
we have $z_n\in B_R$ for all sufficiently large $n$. Admissibility
of $\lambda$ gives
\[
 p_n\in\delta(P_{\lambda z_n})\subseteq W_{z_n},
 \qquad p_n\cdot z_n\ge c_{p_n}.
\]
The limit and \eqref{eq:limit} yield $p\cdot v=c_p$. Thus
$p\in\partial W_v\setminus B_r$ by \eqref{eq:boundary-test}.
Take $V,D$ from Lemma~\ref{lem:exclude}. Since
$\lambda_n x_n\to\lambda v$, eventually $\lambda_n x_n\in V$,
and then $p_n\in D$. Closedness of $D$ gives $p\in D$, a contradiction.

We conclude that $\lambda=1$. Hence $\delta(P_x)\subseteq E(P_x)$
for every $x\in B_R$. Taking joins over $x\in C$ proves
$\delta(C)\subseteq E(C)$ for every $C\in A$.
\end{proof}

The general bound also determines the greatest linear subidentity
when the output generators are prescribed. Here finiteness allows
us to pass from the weak inequality in \eqref{eq:boundary-test} to
the strict one.

\begin{corollary}\label{cor:fixed-P}
Let $P\subseteq B_R\setminus B_r$ be finite. Among linear
subidentities of $A$ whose values all have the form
$\conv(B_r\cup S)$ with $S\subseteq P$, the greatest is
$E_P=\bigvee_{p\in P}\rho_p$.
\end{corollary}
\begin{proof}
By \eqref{eq:finite-hull},
$E_P(C)=\conv(B_r\cup\{p\in P:C\nsubseteq Z_p\})$.
Thus $E_P$ belongs to this class, including the case
$E_\varnothing(C)=B_r$. Let $\delta$ be any member of the class.
Its image is finite, so $\delta\le E$ by
Theorem~\ref{thm:finite-bound}. For $x\in B_R$ we have
$P_x=\bigvee_{0<t<1}P_{tx}$, since $tx\to x$ as $t\uparrow1$.
The images of these bodies under $\delta$ form a finite chain.
As $\delta$ preserves joins, $\delta(P_x)$ is the largest member
of this chain, so $\delta(P_x)=\delta(P_{tx})$ for some $0<t<1$.
Write this value as $\conv(B_r\cup S)$. Each $p\in S$ belongs to
$W_{tx}$ and hence $t(p\cdot x)\ge c_p>0$. Thus $p\cdot x>c_p$.
In particular, $S$ contains no point of $\partial B_R$, where
$c_p=R^2$. By \eqref{eq:point-rankone-kernel}, $\rho_p(P_x)=P_p$
for every $p\in S$.
Therefore $\delta(P_x)\subseteq E_P(P_x)$. The result follows by
join preservation.
\end{proof}

\section{The counterexample and a quantitative bound}
\label{sec:conclusion}
\begin{proof}[Proof of Theorem~\ref{thm:main}]
Theorem~\ref{thm:convex-fs} proves that $A$ is a linear FS-lattice.
Theorem~\ref{thm:finite-bound} bounds every linear deflation by $E$.
Every rank-one subidentity is itself a linear deflation, so the
supremum of all linear deflations is exactly $E$. By
Corollary~\ref{cor:strict-gap}, this supremum is strictly below
$\id_A$. Proposition~\ref{prop:retract-necessary} shows that a linear
retract of an algebraic FS-lattice would have a finite-image linear
approximate identity. This is impossible, proving the theorem and
equation~\eqref{eq:finite-envelope-main}.
\end{proof}

We can now determine exactly which of the radial contractions
from Section~\ref{sec:fs} lie below the common bound $E$.

\begin{proposition}\label{prop:sharp}
For $0<\lambda<1$,
\[
 F_\lambda\le E\quad\Longleftrightarrow\quad
 \lambda\le\frac{2r}{R+r}.
\]
\end{proposition}
\begin{proof}
It suffices to compare the two maps on the generators $P_x$.
For $|x|\le r$ both values are $B_r$. Write $x=se$ with $|e|=1$
and $r\le s\le R$. Since $F_\lambda(P_x)=P_{\lambda x}$, we have
\[
 F_\lambda(P_x)\subseteq W_x
 \quad\Longleftrightarrow\quad \lambda se\in W_{se}
 \quad\Longleftrightarrow\quad \lambda s\le\tau(s)
\]
by \eqref{eq:tau} and convexity of $W_{se}$. Thus the largest
permitted $\lambda$ is the minimum of $\tau(s)/s$ on $[r,R]$.
By \eqref{eq:tau},
\[
 \frac{\tau(s)}s=\frac{rR^2}{\Delta(s)},\qquad
 \Delta(s)=rs^2+\sqrt{R^2-r^2}\,s\sqrt{R^2-s^2}.
\]
Completing the square gives
\[
 R^2(R+r)-2\Delta(s)
 =\bigl(\sqrt{R-r}\,s-\sqrt{R+r}\sqrt{R^2-s^2}\bigr)^2.
\]
The square vanishes exactly when $s^2=R(R+r)/2$, which lies
strictly between $r^2$ and $R^2$. Hence $\max\Delta=R^2(R+r)/2$
and the minimum ratio is $2r/(R+r)$.
\end{proof}

On $A_{1,2}$ the bound in Proposition~\ref{prop:sharp} is $2/3$.
Figure~\ref{fig:gap} shows where domination fails above this bound.

\begin{corollary}
No linear deflation on $A_{1,2}$ dominates $F_{7/10}$.
\end{corollary}
\begin{proof}
For any unit vector $e$, put $x=\sqrt3\,e$. By \eqref{eq:tau},
\[
 \max\{t:te\in E(P_x)\}=\frac2{\sqrt3}<\frac{7\sqrt3}{10}.
\]
Thus $(7/10)x$ belongs to $F_{7/10}(P_x)$ and lies outside
$E(P_x)$. Theorem~\ref{thm:finite-bound} gives the claim.
\end{proof}

\begin{remark}
In the Scott-continuous setting of \cite[Section~4.2.2]{AJ},
Chen, Kou and Lyu~\cite{CKL} use disks and Abbadini~\cite{Abb}
uses squares, both ordered by reverse inclusion. In each example
the identity is a directed supremum of finitely separated
Scott-continuous maps, but no directed family of Scott-continuous
finite-image subidentities has this supremum. Our lattice $A$,
ordered by inclusion, admits a Scott-continuous finite-image
approximate identity.

For each finite $P\subseteq B_R$, put
\[
 D_P(C)=\conv\bigl(B_r\cup(P\cap\intr C)\bigr).
\]
This is a monotone subidentity with finite image. For a directed
family $(C_i)$, the union is convex, so $C=\bigvee_i C_i$ is the
closure of $\bigcup_i C_i$. If $y\in\intr C$, choose $0<t<1$
close enough to one that $y/t\in C$. There is a point $z$ in some
$C_i$ with $|y-tz|<(1-t)r$. By \eqref{eq:margin},
$tz+(1-t)B_r\subseteq C_i$, so $y\in\intr C_i$. This proves
$\intr C=\bigcup_i\intr C_i$.

Finiteness of $P$ and directedness
now give a single $i$ with $P\cap\intr C\subseteq\intr C_i$.
Thus
\[
 D_P(C)=D_P(C_i)=\bigvee_j D_P(C_j).
\]
The maps $D_P$ form a directed family under enlargement of $P$.
Their pointwise join is the identity because $\intr C$ is dense
in $C$ by \eqref{eq:margin}.
\end{remark}

\subsection*{Conclusion}
The lattices $A_{r,R}$ give a negative answer to the linear retract
question of Huth, Jung and Keimel~\cite[Section~7.2, after Theorem~7.3]{HJK}.
On each of these lattices, the
identity is both a directed join of finitely separated linear maps
and a directed join of Scott-continuous subidentities with finite
image. The join of all linear deflations is exactly the rank-one
envelope $E<\id_A$. The radial contractions satisfy $F_\lambda\le E$
precisely when $\lambda\le 2r/(R+r)$.

\end{document}